\documentclass[11pt,reqno]{amsart}

\usepackage{amsmath,amssymb,mathtools}
\usepackage[top=1.2in,bottom=1in,left=.9in,right=.9in]{geometry}
\usepackage[hidelinks]{hyperref}
\newtheorem{theorem}{Theorem}[section]
\newtheorem{lemma}[theorem]{Lemma}
\newtheorem{corollary}[theorem]{Corollary}
\newtheorem{proposition}[theorem]{Proposition}
\theoremstyle{remark}
\newtheorem*{remark}{Remark}
\numberwithin{equation}{section}

\makeatletter
\@namedef{subjclassname@2020}{%
  \textup{2020} Mathematics Subject Classification}
\makeatother

\newcommand{\Z}{\mathbb{Z}}
\newcommand{\N}{\mathbb{N}}
\newcommand{\C}{\mathbb{C}}
\newcommand{\HH}{\mathbb{H}}
\newcommand{\pb}{\overline{p}}
\newcommand{\PP}{\mathcal{P}}
\newcommand{\cL}{\mathcal{L}}
\newcommand{\cM}{\mathcal{M}}
\newcommand{\leg}[2]{\left(\frac{#1}{#2}\right)}
\newcommand{\coeff}[1]{[q^{#1}]}
\DeclareMathOperator{\SL}{SL}
\DeclareMathOperator{\dens}{dens}

\hypersetup{
  pdftitle={2-adic divisibility of half-integral weight modular forms and Mahlburg's conjecture},
  pdfauthor={Byungchan Kim},
  pdfkeywords={modular forms, Hecke operators, overpartitions, sums of squares}
}

\begin{document}

%%%%%%%%%%%%%%%%%%%%%%%%%%%%%%%%%%%%%%%%%
%               Title, Etc.             %
%%%%%%%%%%%%%%%%%%%%%%%%%%%%%%%%%%%%%%%%%
\title[2-adic divisibility of half-integral weight modular forms]
{2-adic divisibility of half-integral weight modular forms\\
and Mahlburg's conjecture}

\author[B. Kim]{Byungchan Kim}
\address{School of Natural Sciences \& Institute of Convergent Fundamental Studies,
Seoul National University of Science and Technology,
232 Gongneung-ro, Nowon-gu, Seoul, 01811, Republic of Korea}
\email{bkim4@seoultech.ac.kr}

\date{}
\subjclass[2020]{Primary 11F37, 11P83; Secondary 05A17, 11F33}
\keywords{Modular forms of half-integral weight, Hecke operators, divisibility,
theta series, sums of squares, overpartitions}

\begin{abstract}
Let $g$ be a holomorphic modular form of half-integral weight on
$\Gamma_0(N)$ with even real character and integral Fourier coefficients.
We prove that, for every positive integer $\ell$, almost all Fourier
coefficients of $g$ are divisible by $2^\ell$. More precisely, for fixed
weight, level and character, there is a finite union of arithmetic
progressions, of density arbitrarily close to one, on which the
divisibility holds simultaneously for all such forms. The proof combines
a theorem of Serre on Hecke operators in integral weight with an
induction on $\ell$; at each step the theta series is dilated so that
multiplication by it preserves the residue classes obtained at the
preceding step. As a consequence, we prove Mahlburg's conjecture on the
overpartition function. Moreover, for each $\ell$, a single set of
indices of density one serves simultaneously for all overpartition
tuples and for the representations of an integer as a sum of any
positive number of squares.
\end{abstract}

\maketitle

%%%%%%%%%%%%%%%%%%%%%%%%%%%%%%%%%%%%%%%%%%%%%
%             1. Introduction               %
%%%%%%%%%%%%%%%%%%%%%%%%%%%%%%%%%%%%%%%%%%%%%
\section{Introduction}\label{sec:intro}

Let $f(z)=\sum_{n\geq 0}a(n)q^n$, where $q=e^{2\pi iz}$, be a holomorphic
modular form of positive integral weight on a congruence subgroup of
$\SL_2(\Z)$, and suppose that $a(n)\in\Z$ for all $n$. A theorem of
Serre \cite[Th\'eor\`eme~4.7(i)]{S} asserts that, for every integer
$m\geq 2$, there exists a constant $\delta>0$ such that
\begin{equation}\label{eq:serre}
  \#\{1\leq n\leq X : a(n)\not\equiv 0\pmod m\}
       = O_{f,m}\bigl(X/(\log X)^\delta\bigr).
\end{equation}
In particular, almost all coefficients of $f$ are divisible by $m$.
Here and throughout the paper, a property is said to hold for
\emph{almost all} positive integers $n$ if the number of exceptions not
exceeding $X$ is $o(X)$ as $X\to\infty$.

For forms of half-integral weight, Serre \cite[(4.13)]{S} points out two
cases in which a result of this kind can be obtained. The first is that
of reduction in characteristic~$2$. Indeed, let
\begin{equation}\label{eq:theta}
  \theta(z)=\sum_{u\in\Z}q^{u^2}=1+2\sum_{u\geq 1}q^{u^2}.
\end{equation}
If $g$ has weight $k+1/2$ with integral Fourier coefficients, then $g\theta$ has weight $k+1$ and
$g\theta\equiv g\pmod 2$, so that \eqref{eq:serre} applies to the parity
of the coefficients of $g$. The second case is that of weight $1/2$,
in which the nonzero coefficients are supported on finitely many square
classes. We refer to Balog, Darmon and Ono \cite{BDO} for a further
discussion of divisibility in half-integral weight, and for results
modulo powers of odd primes under additional hypotheses.

Already modulo $4$, the first argument encounters a difficulty. For
every positive
odd integer $a$, the coefficient of $q$ in $\theta^a$ is $2a$, so that no
such power of $\theta$ is congruent to $1$ modulo $4$. Moreover, writing
$g(z)=\sum_{n\geq 0}b_g(n)q^n$, we have
\begin{equation}\label{eq:firstconvolution}
   \coeff{n}(g\theta)=b_g(n)
      +2\sum_{\substack{u\geq 1\\ u^2\leq n}} b_g(n-u^2),
\end{equation}
and the number of shifts $u^2$ occurring in \eqref{eq:firstconvolution}
grows with $n$. Thus the knowledge that $b_g(m)$ is even for almost all
$m$ does not suffice to control the sum on the right. Indeed, if $E(X)$
denotes the number of odd coefficients $b_g(m)$ with $0\leq m\leq X$,
then counting the indices $m+u^2\leq X$ separately for each $u$ yields
only the upper bound $\sqrt X\,E(X)$ for the number of $n\leq X$ at
which this sum contains an odd term, and even the estimate
\eqref{eq:serre} for $E(X)$ is insufficient for this purpose.

We overcome this difficulty by keeping track of complete arithmetic
progressions. For an integer $k\geq 0$, a positive integer $N$ divisible
by $4$, and an even real Dirichlet character $\psi$ modulo $N$, we put
\[
   \cL_{k,N,\psi}
      =M_{k+1/2}(\Gamma_0(N),\psi)\cap\Z[[q]].
\]
Here the space on the right is defined by means of the theta multiplier,
as recalled in Section~\ref{sec:prelim}; in particular, every form in
$\cL_{k,N,\psi}$ is holomorphic at all cusps. We write
$\N=\{1,2,\ldots\}$. Our main result is the following.

\begin{theorem}\label{thm:main}
Let $k$ be a nonnegative integer, let $N$ be a positive integer divisible
by $4$, and let $\psi$ be an even real Dirichlet character modulo $N$.
For every positive integer $\ell$ and every $0<\varepsilon<1$, there exist
an odd squarefree positive integer $D$ relatively prime to $N$ and a set
$R\subseteq(\Z/D^2\Z)\setminus\{0\}$ such that
\begin{enumerate}
\item\label{item:main-size}
  $|R|/D^2>1-\varepsilon$, and
\item\label{item:main-cong}
  if $n\bmod D^2\in R$, then $b_g(n)\equiv 0\pmod{2^\ell}$ for every
  $g\in\cL_{k,N,\psi}$.
\end{enumerate}
In particular, for every positive integer $\ell$,
\begin{equation}\label{eq:main-density}
  \#\{1\leq n\leq X : 2^\ell\nmid b_g(n)
       \text{ for some }g\in\cL_{k,N,\psi}\}=o(X).
\end{equation}
\end{theorem}

The assertion \eqref{eq:main-density} extends the density-one conclusion
of Serre's theorem to the moduli $2^\ell$ in half-integral weight; for
general $\ell$, however, our argument yields no saving of a power of
$\log X$ as in \eqref{eq:serre}. The additional information contained in
part~(\ref{item:main-cong}) of the theorem is that each of the selected
residue classes consists entirely of indices at which the congruence
holds. The modulus $D^2$ may depend on $\varepsilon$, but each choice of
$D$ and $R$ is valid for the whole lattice $\cL_{k,N,\psi}$, including
the forms with nonzero constant term.

It is this stronger assertion that makes an induction on $\ell$
possible. Suppose that divisibility by $2^j$ has been established on a
collection of complete residue classes modulo $D^2$. If $g$ is multiplied
by $\theta(D^2z)$, then every shift $n-D^2u^2$ remains in the residue
class of $n$, and consequently
\[
    \coeff{n}\bigl(g(z)\theta(D^2z)\bigr)
                   \equiv b_g(n)\pmod{2^{j+1}}
\]
for every $n$ in the selected classes. A result of Serre on Hecke
operators then provides arithmetic progressions on which the
coefficients of the product, which is a form of integral weight, are
divisible by $2^{j+1}$. Intersecting these progressions with the classes
already obtained completes the inductive step. A dilated theta series
was used for a single progression by Balog, Darmon and Ono \cite{BDO},
who multiplied by $\theta(5z)$ in order to prove a congruence for
Cohen's numbers $H(5,n)$ with $n\equiv 1\pmod 5$. In the present
argument, the progressions obtained at one step determine the dilation,
and hence the level, at the next step.

A related question concerns the dependence of the $2$-adic valuation
of a coefficient on the prime divisors of its index. In recent work on
powers of the Dedekind eta function, Wang \cite[Sections~2 and~4]{Wang}
considers spaces obtained from cusp forms on $\SL_2(\Z)$ with a power
of the eta multiplier. For a column of integral forms constructed in
the Hecke span, and after a fixed scaling, his Proposition~4.4 yields a
factor of $2$ for each prime divisor of a squarefree index prime to the
auxiliary level $2$ or $6$. Our proof, by contrast, uses only Hecke
operators in integral weight and applies to every level $N$ divisible
by $4$.

As an application of our result, we study the $2$-adic valuations of
the number of overpartitions of $n$ and of the number of
representations of $n$ as a sum of squares. An \emph{overpartition} of
a nonnegative integer $n$ is a partition of $n$ in which the first
occurrence of each distinct part may be overlined. Let $\pb(n)$ denote
the number of overpartitions of $n$, with the convention $\pb(0)=1$. As
shown by Corteel and Lovejoy \cite{CL},
\begin{equation}\label{eq:overgf}
   \sum_{n\geq 0}\pb(n)q^n
      =\prod_{m\geq 1}\frac{1+q^m}{1-q^m}
      =1+2q+4q^2+8q^3+14q^4+\cdots.
\end{equation}
For a partition $\lambda$ of $n$, let $d(\lambda)$ denote the number of
distinct parts of $\lambda$. Since each distinct part may or may not be
overlined,
\[
       \pb(n)=\sum_{\lambda\vdash n}2^{d(\lambda)}.
\]
Thus $\pb(n)$ is even for $n\geq 1$, and only the partitions with exactly
one distinct part contribute modulo $4$. Such partitions correspond
bijectively to the divisors of $n$, and the number of divisors of $n$ is
odd precisely when $n$ is a square. Hence
\[
   \pb(n)\equiv
   \begin{cases}
      2\pmod 4 & \text{if $n$ is a square},\\
      0\pmod 4 & \text{otherwise}.
   \end{cases}
\]
For higher powers of $2$, partitions with several distinct parts must be
taken into account.

Using a connection with sums of squares, Mahlburg \cite{M} proved that
$64\mid\pb(n)$ for almost all $n$, and he conjectured that the same
assertion holds with $64$ replaced by an arbitrary power of $2$. The
author \cite{Kim08} proved the conjecture for the modulus $128$, and
Xiong \cite{X} proved it for the modulus $256$ by means of ternary
quadratic forms. As a consequence of Theorem~\ref{thm:main}, we obtain
the conjecture in full.

\begin{corollary}[Mahlburg's conjecture]\label{cor:mahlburg}
For every positive integer $\ell$,
\[
   \lim_{X\to\infty}
       \frac{\#\{1\leq n\leq X : \pb(n)\equiv 0\pmod{2^\ell}\}}{X}=1.
\]
\end{corollary}

There is also an extensive literature on explicit congruences for
$\pb(n)$ modulo powers of $2$. For instance, Hirschhorn and Sellers
\cite{HS} proved that $\pb(9n+6)\equiv 0\pmod 8$ for every $n\geq 0$,
Xue and Yao \cite{XY} obtained explicit congruences modulo $2048$,
and Liang \cite{Liang} established two infinite families of congruences
modulo $512$. The density question asks what proportion of the positive
integers is covered for a given modulus. Our proof of
Corollary~\ref{cor:mahlburg} provides, for any prescribed $\varepsilon>0$,
a finite collection of arithmetic progressions of total density greater
than $1-\varepsilon$ on which the congruence holds.

For a positive integer $\alpha$, let $\pb_\alpha(n)$ denote the number
of ordered $\alpha$-tuples of overpartitions whose sizes sum to $n$;
thus $\pb_1(n)=\pb(n)$. For results on overpartition pairs we refer to
Bringmann and Lovejoy \cite{BL} and to \cite{Kim11}. For arbitrary
$\alpha$, Keister, Sellers and Vary \cite[Theorem~8]{KSV} showed that if
$\alpha=2^a b$ with $b$ odd, then $2^{a+1}\mid\pb_\alpha(n)$ for every
$n\geq 1$. If an exceptional set of density zero is allowed, then the
power of $2$ can be prescribed independently of $\alpha$.

For a positive integer $d$, let
\[
    r_d(n)=\#\{(x_1,\ldots,x_d)\in\Z^d :
                         x_1^2+\cdots+x_d^2=n\}
\]
denote the number of representations of $n$ as a sum of $d$ squares.
The link between the two families is particularly simple. Let
$\Theta(q)=\sum_{u\in\Z}q^{u^2}$ denote the formal power series in
\eqref{eq:theta}. By Gauss's identity and \eqref{eq:overgf},
\begin{equation}\label{eq:twofamilies}
  \sum_{n\geq 0}r_d(n)q^n=\Theta(q)^d,\qquad
  \sum_{n\geq 0}(-1)^n\pb_\alpha(n)q^n=\Theta(q)^{-\alpha}.
\end{equation}
For even $d$, the first series is a modular form of integral weight, and
the divisibility of $r_d(n)$ follows from Serre's theorem, as noted in
\cite[(4.8)]{S}; in this case Ono and Taguchi
\cite[Theorem~1.1(3)]{OT} obtained a more precise result in terms of
the number of odd primes dividing $n$ exactly once. For odd $d$ we apply
Theorem~\ref{thm:main}. The periodicity of the powers of $\Theta(q)$
modulo $2^\ell$ then allows us to treat all exponents simultaneously.

\begin{corollary}\label{cor:joint}
Let $\ell$ be a positive integer. For almost all positive integers $n$,
\begin{equation}\label{eq:joint}
   r_d(n)\equiv\pb_\alpha(n)\equiv 0\pmod{2^\ell}
          \qquad\text{for all }d,\alpha\geq 1.
\end{equation}
More precisely, for every $0<\varepsilon<1$ there exist an odd squarefree
positive integer $D$ and a set $R$ of nonzero residue classes modulo
$D^2$ with $|R|/D^2>1-\varepsilon$ such that \eqref{eq:joint} holds whenever
$n\bmod D^2\in R$.
\end{corollary}

The paper is organized as follows. In Section~\ref{sec:prelim} we recall
the facts on modular forms that are needed, and we derive a lemma on
divisibility along complete residue classes in integral weight.
Theorem~\ref{thm:main} is proved in Section~\ref{sec:proof}, and
Corollaries~\ref{cor:mahlburg} and~\ref{cor:joint} are proved in
Section~\ref{sec:applications}.

%%%%%%%%%%%%%%%%%%%%%%%%%%%%%%%%%%%%%%%%%%%%%
%      2. Modular forms and Hecke operators  %
%%%%%%%%%%%%%%%%%%%%%%%%%%%%%%%%%%%%%%%%%%%%%
\section{Modular forms and a density lemma}\label{sec:prelim}

In this section we fix our conventions for modular forms of integral
and half-integral weight, and we use the action of the Hecke operators
in integral weight to obtain divisibility on complete residue classes.
Throughout, $\coeff{n}f$ denotes the coefficient of $q^n$ in a power
series $f$, and congruences between power series are understood
coefficientwise.

\subsection{Modular forms and the theta multiplier}\label{subsec:theta}
Let $\HH$ denote the complex upper half-plane. For a positive integer
$L$, put
\[
  \Gamma_0(L)=
     \left\{\begin{pmatrix}a&b\\c&d\end{pmatrix}\in\SL_2(\Z):
                                      c\equiv 0\pmod L\right\}.
\]
For $\gamma=\left(\begin{smallmatrix}a&b\\c&d\end{smallmatrix}\right)
\in\SL_2(\Z)$ and $z\in\HH$, we write $\gamma z=(az+b)/(cz+d)$. Let $K$
be a positive integer, and let $\chi$ be a Dirichlet character modulo
$L$ with $\chi(-1)=(-1)^K$. We denote by $M_K(\Gamma_0(L),\chi)$ the
space of holomorphic functions $f$ on $\HH$ which satisfy
\begin{equation}\label{eq:int-law}
     f(\gamma z)=\chi(d)(cz+d)^K f(z)
     \qquad\text{for all }\gamma\in\Gamma_0(L)
\end{equation}
and are holomorphic at all cusps. As usual, the character is omitted
from the notation when it is trivial. For general background on these
spaces we refer to \cite{DI,DS}.

Let $\chi_{-4}$ denote the nontrivial Dirichlet character modulo $4$.
For an odd positive integer $d$, put
\[
   \varepsilon_d=
      \begin{cases}
          1 & \text{if } d\equiv 1\pmod 4,\\
          i & \text{if } d\equiv 3\pmod 4.
      \end{cases}
\]
We shall use the following classical transformation formula for the
theta series. It suffices to state it for $d>0$, since $\gamma$ and
$-\gamma$ act identically on $\HH$.

\begin{theorem}[Theta transformation formula {\cite[Chapters~III and IV]{Kob}, \cite{Sh}}]\label{thm:theta}
The function $\theta$ defined by \eqref{eq:theta} is holomorphic on
$\HH$ and at the cusps of $\Gamma_0(4)$. For every
$\gamma=\left(\begin{smallmatrix}a&b\\c&d\end{smallmatrix}\right)
\in\Gamma_0(4)$ with $d>0$, we have
\[
    \theta(\gamma z)=j(\gamma,z)\theta(z),\qquad
    j(\gamma,z)=\varepsilon_d^{-1}\leg{c}{d}(cz+d)^{1/2},
\]
where $\leg{c}{d}$ is the Jacobi symbol, which is equal to $1$ for
$d=1$, and the square root is taken in the principal branch.
\end{theorem}

For $d<0$ we set $j(\gamma,z)=j(-\gamma,z)$. Since $c$ and $d$ are
relatively prime, squaring gives
\begin{equation}\label{eq:j-square}
     j(\gamma,z)^2=\chi_{-4}(d)(cz+d)
                       \qquad\text{for all }\gamma\in\Gamma_0(4).
\end{equation}
Indeed, for $d>0$ this follows from $\varepsilon_d^{-2}=\chi_{-4}(d)$,
and both factors on the right-hand side change sign when $\gamma$ is
replaced by $-\gamma$, so that neither side is affected by this
replacement.

For the remainder of the paper, $k$, $N$ and $\psi$ are as in
Theorem~\ref{thm:main}. Since $\Gamma_0(N)\subseteq\Gamma_0(4)$, the
multiplier $j(\gamma,z)$ is defined for every $\gamma\in\Gamma_0(N)$.
The space $M_{k+1/2}(\Gamma_0(N),\psi)$ consists of the holomorphic
functions $g$ on $\HH$ which are holomorphic at all cusps and satisfy
\begin{equation}\label{eq:half-law}
    g(\gamma z)=\psi(d)j(\gamma,z)^{2k+1}g(z)
                      \qquad\text{for all }\gamma\in\Gamma_0(N).
\end{equation}
The assumption $\psi(-1)=1$ makes \eqref{eq:half-law} compatible with
our convention for $-\gamma$. In this notation,
$\theta\in M_{1/2}(\Gamma_0(4))$.

The spaces $M_{\kappa+1/2}(\Gamma_0(L),\chi)$ are defined in the same
way for every integer $\kappa\geq 0$, every positive integer $L$
divisible by $4$ and every even Dirichlet character $\chi$ modulo $L$.
For a positive integer $m$, the operator $V(m)$ acts on functions on
$\HH$ by
\[
     (f|V(m))(z)=f(mz),
\]
and we denote by $\chi_m$ the Dirichlet character modulo $4m$ given by
\[
    \chi_m(d)=\leg{m}{d}
       \qquad\text{for every integer $d$ relatively prime to $4m$,}
\]
where the symbol on the right is the Kronecker symbol; as usual,
$\chi_m(d)=0$ if $d$ is not relatively prime to $4m$. We shall use the
following standard fact.

\begin{lemma}[{\cite[Section~3.4, Lemma~2, p.~40]{SS}}]\label{lem:V}
Let $\kappa\geq 0$ and $m\geq 1$ be integers, let $L$ be a positive
integer divisible by $4$, and let $\chi$ be an even Dirichlet character
modulo $L$. Then $V(m)$ maps $M_{\kappa+1/2}(\Gamma_0(L),\chi)$ into
$M_{\kappa+1/2}(\Gamma_0(Lm),\chi\chi_m)$, where the product
$\chi\chi_m$ is regarded as a character modulo $Lm$; this is possible
because $4\mid L$, so that both $L$ and $4m$ divide $Lm$.
\end{lemma}

\subsection{Hecke operators in integral weight}
For positive integers $K$ and $L$ and a real Dirichlet character $\chi$
modulo $L$ with $\chi(-1)=(-1)^K$, we put
\[
    \cM_{K,L,\chi}=M_K(\Gamma_0(L),\chi)\cap\Z[[q]].
\]
The case $K=1$ is allowed here; it occurs when $k=0$. We recall the
action on Fourier coefficients of the Hecke operator at a prime not
dividing the level.

\begin{proposition}[{\cite[Proposition~3.4.3]{DI}}]\label{prop:hecke}
Let $p$ be a prime with $p\nmid L$. If
$f(z)=\sum_{n\geq 0}a_f(n)q^n\in M_K(\Gamma_0(L),\chi)$, then
$T_pf$ belongs to the same space and
\begin{equation}\label{eq:hecke}
   \coeff{n}T_pf=a_f(pn)+\chi(p)p^{K-1}a_f(n/p)
                     \qquad\text{for all }n\geq 0.
\end{equation}
Here $a_f(n/p)=0$ if $p\nmid n$, and $a_f(0/p)=a_f(0)$.
\end{proposition}
Since
$\chi(p)=\pm1$, the operator $T_p$ preserves $\cM_{K,L,\chi}$.

The following result of Serre is the arithmetic input to our proof. We
state it only in the special case of integral coefficients and a power
of $2$. A set $\PP$ of primes is said to have \emph{positive density
among the primes} if the limit of
$\#\{p\in\PP:p\leq X\}/\#\{p\text{ prime}:p\leq X\}$ as $X\to\infty$
exists and is positive.

\begin{theorem}[Serre {\cite[Exercise~6.4]{S}, \cite[p.~3420]{L}}]\label{thm:annihilation}
Let $K$, $L$ and $\chi$ be as above, and let $s\geq 1$ be an integer.
The set of primes $p\equiv -1\pmod{2^sL}$ for which
\begin{equation}\label{eq:annihilation}
       T_pf\equiv 0\pmod{2^s}
                \qquad\text{for every }f\in\cM_{K,L,\chi}
\end{equation}
has positive density among the primes.
\end{theorem}

This is the assertion concerning the set $P_0^-$ in \cite[(6.4)]{S},
with coefficient ring $\Z$ and ideal $(2^s)$; it is stated for the full
space of modular forms in \cite{L}. Two features of the statement are
essential for our purposes. First, the same primes serve for every $f$
in the lattice $\cM_{K,L,\chi}$. Second, no condition of vanishing at
the cusps is imposed. In particular, the constant term in
\eqref{eq:hecke} is consistent with \eqref{eq:annihilation}, since
\[
    1+\chi(p)p^{K-1}
      \equiv 1+\chi(-1)(-1)^{K-1}=0\pmod{2^s}.
\]

For a prime $p$ and an integer $n\geq 0$, we write $p\parallel n$ if
$p\mid n$ and $p^2\nmid n$. Let $p$ be a prime as in
Theorem~\ref{thm:annihilation}, and suppose that $p\parallel n$, say
$n=pu$. Since $p\nmid u$, the second term in \eqref{eq:hecke} vanishes
at the index $u$, and it follows that
\begin{equation}\label{eq:once}
      a_f(n)=\coeff{u}T_pf\equiv 0\pmod{2^s}
                   \qquad\text{for every }f\in\cM_{K,L,\chi}.
\end{equation}
The condition $p\parallel n$ describes exactly the $p-1$ residue classes
$p,2p,\ldots,(p-1)p$ modulo $p^2$. We now combine finitely many
conditions of this kind.

\subsection{A density lemma}\label{subsec:density}
For a set $A\subseteq\Z_{\geq 0}$, we write
\[
     A(X)=\#\{1\leq n\leq X:n\in A\},\qquad
     \dens A=\lim_{X\to\infty}\frac{A(X)}{X},
\]
the latter whenever the limit exists. We say that $A$ is \emph{periodic
modulo $m$} if membership in $A$ depends only on the residue class
modulo $m$, the index $n=0$ included. Such a set is a union of complete
residue classes in $\Z_{\geq 0}$, and its density is the number of these
classes divided by $m$.

\begin{lemma}\label{lem:periodic}
Let $K$, $L$ and $\chi$ be as above. For every integer $s\geq 1$, every
$0<\eta<1$ and every finite set $S$ of primes, there exists a finite set
$P$ of primes, disjoint from $S$, such that the integer
$Q=\prod_{p\in P}p$ is relatively prime to $2L$, the set
\[
        E=\{n\geq 0:p\parallel n\text{ for some }p\in P\}
\]
has density greater than $1-\eta$, and
\[
      \coeff{n}f\equiv 0\pmod{2^s}
          \qquad\text{for all $n\in E$ and all $f\in\cM_{K,L,\chi}$.}
\]
Moreover, $E$ is periodic modulo $Q^2$ and does not contain the residue
class of $0$.
\end{lemma}

\begin{proof}
Let $\PP$ denote the set of primes in Theorem~\ref{thm:annihilation}
from which the primes in $S$ and the prime divisors of $2L$ have been
removed. By \eqref{eq:once}, every finite subset $P$ of $\PP$ yields the
required congruence on $E$. It remains to choose $P$ so that the density
of $E$ is sufficiently large.

Since the removal of finitely many primes does not affect the density,
$\PP$ has positive density among the primes. It follows by partial
summation that
\begin{equation}\label{eq:reciprocals}
             \sum_{p\in\PP}\frac{1}{p}=\infty.
\end{equation}

For a prime $p$, precisely $p^2-p+1$ residue classes modulo $p^2$ fail
the condition $p\parallel n$. Since the moduli $p^2$ with $p\in P$ are
pairwise relatively prime, the Chinese remainder theorem shows that $E$
is periodic modulo $Q^2$ and that
\begin{equation}\label{eq:product}
   1-\dens E
       =\prod_{p\in P}\left(1-\frac{p-1}{p^2}\right)
       \leq\exp\left(-\frac12\sum_{p\in P}\frac1p\right),
\end{equation}
where we have used the inequalities $(p-1)/p^2\geq 1/(2p)$ and
$1-x\leq e^{-x}$. By \eqref{eq:reciprocals}, the finite set $P$ can be
chosen so that the right-hand side of \eqref{eq:product} is less than
$\eta$. Finally, no multiple of $Q^2$ satisfies $p\parallel n$ for any
$p\in P$, and so $E$ does not contain the residue class of $0$ modulo
$Q^2$.
\end{proof}

The estimate \eqref{eq:serre} by itself bounds only the number of
exceptional indices. Lemma~\ref{lem:periodic}, by contrast, provides
complete residue classes modulo $Q^2$ on which divisibility holds, and
this is precisely the information required in order to choose the
argument of the next theta series.

%%%%%%%%%%%%%%%%%%%%%%%%%%%%%%%%%%%%%%%%%%%%%
%            3. The main theorem             %
%%%%%%%%%%%%%%%%%%%%%%%%%%%%%%%%%%%%%%%%%%%%%
\section{Proof of Theorem~\ref{thm:main}}\label{sec:proof}

We first determine the effect of a dilation of the theta series on the
level and the character of the product, and we then examine the same
operation on Fourier coefficients.

\subsection{The product with a dilated theta series}
For a positive integer $D$ and $g\in\cL_{k,N,\psi}$, put
\[
      H_D(g)(z)=g(z)\theta(D^2z).
\]

The choice of the square $D^2$ serves two purposes. First, it preserves
the theta multiplier: the dilation $z\mapsto Dz$ would introduce the
quadratic character $\chi_D$, whereas $\theta(D^2z)$ has the same
multiplier as $\theta$ itself. Second, it ensures that all the shifts
arising from multiplication by the dilated theta series are of the form
$D^2u^2$, and hence are multiples of $D^2$. Since the divisibility
obtained at each step of the induction holds on complete residue
classes modulo $D^2$, this is precisely what is required in
Lemma~\ref{lem:shift} and in the proof of Theorem~\ref{thm:main}.

\begin{lemma}\label{lem:dilation}
For every positive integer $D$, we have
\begin{equation}\label{eq:newlevel}
       H_D(g)\in\cM_{k+1,ND^2,\psi\chi_{-4}^{\,k+1}}
             \qquad\text{for every }g\in\cL_{k,N,\psi},
\end{equation}
where the character $\psi\chi_{-4}^{\,k+1}$ is regarded as a character
modulo $ND^2$.
\end{lemma}

\begin{proof}
We apply Lemma~\ref{lem:V} to $\theta\in M_{1/2}(\Gamma_0(4))$ with
$m=D^2$. Since $\leg{D^2}{d}=1$ for every integer $d$ relatively prime
to $4D^2$, the character $\chi_{D^2}$ is trivial, and therefore
$\theta(D^2z)\in M_{1/2}(\Gamma_0(4D^2))$; that is,
\begin{equation}\label{eq:dilated}
    \theta(D^2\gamma z)=j(\gamma,z)\theta(D^2z)
          \qquad\text{for all }\gamma\in\Gamma_0(4D^2).
\end{equation}

Since $4\mid N$, the group $\Gamma_0(ND^2)$ is contained in both
$\Gamma_0(N)$ and $\Gamma_0(4D^2)$. Hence, for every
$\gamma=\left(\begin{smallmatrix}a&b\\c&d\end{smallmatrix}\right)
\in\Gamma_0(ND^2)$, it follows from \eqref{eq:half-law},
\eqref{eq:dilated} and \eqref{eq:j-square} that
\begin{align*}
    H_D(g)(\gamma z)
       &=\psi(d)j(\gamma,z)^{2k+2}H_D(g)(z)\\
       &=\psi(d)\chi_{-4}(d)^{k+1}(cz+d)^{k+1}H_D(g)(z).
\end{align*}
Here the character $\psi\chi_{-4}^{\,k+1}$ takes the value $(-1)^{k+1}$
at $-1$, as required in weight $k+1$. Moreover, $g(z)$ and
$\theta(D^2z)$ are holomorphic at all cusps, and hence so is their
product. Thus $H_D(g)\in M_{k+1}(\Gamma_0(ND^2),\psi\chi_{-4}^{\,k+1})$.
Finally, both factors have integral Fourier coefficients at infinity,
which proves \eqref{eq:newlevel}.
\end{proof}

\subsection{Preserving a residue class}
The next observation is a statement about formal power series. The
index $0$ is included in the hypothesis so that the first step of the
induction applies also to forms with nonzero constant term.

\begin{lemma}\label{lem:shift}
Let $D\geq 1$ and $j\geq 0$ be integers, let $r\in\Z/D^2\Z$, and let
$F(q)=\sum_{n\geq 0}b(n)q^n\in\Z[[q]]$. Suppose that
\[
    b(m)\equiv 0\pmod{2^j}
       \qquad\text{for all }m\geq 0\text{ with }m\equiv r\pmod{D^2}.
\]
Then, for every $n\geq 0$ with $n\equiv r\pmod{D^2}$, we have
\begin{equation}\label{eq:gain}
       \coeff{n}\bigl(F(q)\Theta(q^{D^2})\bigr)
                \equiv b(n)\pmod{2^{j+1}}.
\end{equation}
\end{lemma}

\begin{proof}
The difference of the two sides of \eqref{eq:gain} is
\begin{equation}\label{eq:shift}
      2\sum_{\substack{u\geq 1\\ D^2u^2\leq n}} b(n-D^2u^2).
\end{equation}
Every index occurring in this sum is nonnegative and congruent to $r$
modulo $D^2$. Hence every summand is divisible by $2^j$, and the factor
$2$ in front of the sum yields the assertion.
\end{proof}

To illustrate how the two lemmas are combined, we consider the passage
from the modulus $2$ to the modulus $4$. Applying
Lemma~\ref{lem:periodic} with $s=1$ to the space containing all the
products $g(z)\theta(z)$, we obtain an integer $D_1$ and a set $E_1$,
periodic modulo $D_1^2$, on which all the coefficients of these products
are even. Since $\theta\equiv 1\pmod 2$, the coefficient $b_g(n)$ is
even for every $n\in E_1$. We next form the product $g(z)\theta(D_1^2z)$.
By Lemma~\ref{lem:shift}, its coefficients agree with $b_g(n)$ modulo
$4$ at every index $n\in E_1$. On the other hand,
Lemma~\ref{lem:dilation} allows us to apply Lemma~\ref{lem:periodic} at
level $ND_1^2$ with $s=2$, which yields a second set $E_2$ on which the
coefficients of the new product are divisible by $4$. We conclude that
$4\mid b_g(n)$ whenever $n\in E_1\cap E_2$.

The order in which the choices are made is essential: the set $E_1$
determines the dilation of the second theta series, and this dilation
in turn determines the level at which $E_2$ is chosen. Both sets can be
chosen to have density as close to one as desired. We now carry out this
argument for arbitrary $\ell$.

\subsection{The induction}
\begin{proof}[Proof of Theorem~\ref{thm:main}]
Fix $\ell\geq 1$ and $0<\varepsilon<1$, and put
\[
       \eta=\frac{\varepsilon}{\ell},\qquad
       D_0=1,\qquad B_0=\Z_{\geq 0}.
\]
For $0\leq j\leq\ell$ we shall construct an odd squarefree positive
integer $D_j$ relatively prime to $N$ and a set
$B_j\subseteq\Z_{\geq 0}$, periodic modulo $D_j^2$, such that
\begin{equation}\label{eq:induct}
    2^j\mid b_g(n)
        \qquad\text{for all $n\in B_j$ and all $g\in\cL_{k,N,\psi}$}
\end{equation}
and such that, for $j\geq 1$,
\begin{equation}\label{eq:loss}
       0\notin B_j,\qquad \dens B_j>1-j\eta.
\end{equation}
For $j=0$, the assertion \eqref{eq:induct} merely expresses the
integrality of all the coefficients, including $b_g(0)$.

Suppose that $0\leq j<\ell$ and that $D_j$ and $B_j$ have been
constructed. Applying Lemma~\ref{lem:shift} to each residue class
contained in $B_j$, we obtain
\begin{equation}\label{eq:comparison}
    \coeff{n}H_{D_j}(g)\equiv b_g(n)\pmod{2^{j+1}}
       \qquad\text{for all $n\in B_j$ and all $g\in\cL_{k,N,\psi}$.}
\end{equation}
By Lemma~\ref{lem:dilation}, all the products $H_{D_j}(g)$ lie in one
and the same lattice of forms of integral weight. We therefore apply
Lemma~\ref{lem:periodic} with
\[
  K=k+1,\qquad L=ND_j^2,\qquad
  \chi=\psi\chi_{-4}^{\,k+1},\qquad s=j+1,
\]
with $\eta$ as above and with $S=\varnothing$, and we denote by
$Q_{j+1}$ and $E_{j+1}$ the integer and the set furnished by that lemma.
Then $\dens E_{j+1}>1-\eta$ and
\begin{equation}\label{eq:integral-step}
    \coeff{n}H_{D_j}(g)\equiv 0\pmod{2^{j+1}}
       \qquad\text{for all $n\in E_{j+1}$ and all $g\in\cL_{k,N,\psi}$.}
\end{equation}
Put
\[
      D_{j+1}=D_j Q_{j+1},\qquad B_{j+1}=B_j\cap E_{j+1}.
\]
The congruences \eqref{eq:comparison} and \eqref{eq:integral-step} give
\eqref{eq:induct} with $j+1$ in place of $j$.

The integer $Q_{j+1}$ is squarefree and relatively prime to $2ND_j$;
hence $D_{j+1}$ is odd, squarefree and relatively prime to $N$. Since
$B_j$ and $E_{j+1}$ are periodic modulo $D_j^2$ and $Q_{j+1}^2$,
respectively, the set $B_{j+1}$ is periodic modulo $D_{j+1}^2$.
Moreover, $0\notin E_{j+1}$, and so $0\notin B_{j+1}$. Counting the
residue classes lost in passing from $B_j$ to $B_{j+1}$, and recalling
that $\dens B_0=1$, we find
\[
   \dens B_{j+1}\geq \dens B_j-(1-\dens E_{j+1})
                  > 1-j\eta-\eta.
\]
This proves \eqref{eq:loss} and completes the induction.

Take $D=D_\ell$, and let $R$ be the set of residue classes modulo $D^2$
whose union is $B_\ell$. By \eqref{eq:induct} and \eqref{eq:loss}, the
set $R$ does not contain the class of $0$, the congruence in
part~(\ref{item:main-cong}) of the theorem holds, and
\[
      \frac{|R|}{D^2}=\dens B_\ell>1-\ell\eta=1-\varepsilon,
\]
which is part~(\ref{item:main-size}).
Since every choice was made for the whole space in question, the same
$D$ and $R$ serve for every $g\in\cL_{k,N,\psi}$.

It remains to prove \eqref{eq:main-density}. Let
\[
     A_\ell=\{n\in\N:2^\ell\nmid b_g(n)
                           \text{ for some }g\in\cL_{k,N,\psi}\}.
\]
For each $\varepsilon$, with $D$ and $R$ as above, the set $A_\ell$ is
disjoint from every residue class in $R$, and each of the remaining
classes contains at most $X/D^2+1$ integers in $[1,X]$. Thus
\[
   A_\ell(X)\leq (D^2-|R|)\left(\frac{X}{D^2}+1\right)
                         \leq \varepsilon X+D^2.
\]
Letting $X\to\infty$ with $\varepsilon$ fixed, we obtain
\[
       0\leq\limsup_{X\to\infty}\frac{A_\ell(X)}{X}\leq\varepsilon.
\]
Since the set $A_\ell$ depends only on $\ell$ and on the space
$\cL_{k,N,\psi}$, and not on $\varepsilon$, letting $\varepsilon$ tend to zero
yields \eqref{eq:main-density}.
\end{proof}

\begin{remark}
Only finitely many applications of Theorem~\ref{thm:annihilation} are
required, and at each application the level has already been fixed.
Consequently, no lower bound for the density of the set of primes in
that theorem which is uniform in the level is needed. Moreover, $D$ may
be required to be relatively prime to any prescribed positive integer;
it suffices to include the prime divisors of that integer in the set $S$
at every step.
\end{remark}

%%%%%%%%%%%%%%%%%%%%%%%%%%%%%%%%%%%%%%%%%%%%%
%               4. Applications             %
%%%%%%%%%%%%%%%%%%%%%%%%%%%%%%%%%%%%%%%%%%%%%
\section{Sums of squares and overpartitions}\label{sec:applications}

The generating function for overpartitions is the reciprocal of a theta
series. We first explain why, for our purposes, this reciprocal may be
replaced by a positive odd power of the same series. We then show how a
single set of arithmetic progressions can be chosen for both families
in \eqref{eq:twofamilies}.

\subsection{Powers of the theta series}
In this section $q$ is regarded as a formal variable. Recall Jacobi's
triple product identity \cite[Chapter~2]{An}, which for $0<|q|<1$
and $x\in\C^\times$ takes the form
\[
    \sum_{u\in\Z} x^u q^{u^2}
      =\prod_{m\geq 1}(1-q^{2m})(1+xq^{2m-1})(1+x^{-1}q^{2m-1}).
\]
Setting $x=-1$ and noting that $(-1)^{u^2}=(-1)^u$, we obtain Gauss's
identity
\begin{equation}\label{eq:gauss}
  \Theta(-q)=\prod_{m\geq 1}(1-q^{2m})(1-q^{2m-1})^2
     =\prod_{m\geq 1}\frac{(1-q^m)^2}{1-q^{2m}}
     =\prod_{m\geq 1}\frac{1-q^m}{1+q^m},
\end{equation}
in which the second equality follows by separating the factors of
$\prod_{m\geq 1}(1-q^m)$ with even and with odd $m$. All the products in
\eqref{eq:gauss} are well defined in $\Z[[q]]$, and \eqref{eq:gauss}
holds as an identity of formal power series.

The coefficient of $q^n$ in $\Theta(q)^d$ is the number of ordered
$d$-tuples of integers whose squares sum to $n$, all choices of signs
being counted; this is the first identity in \eqref{eq:twofamilies}. On
the other hand, the generating function for overpartition
$\alpha$-tuples is the $\alpha$-th power of \eqref{eq:overgf}, so that,
by \eqref{eq:gauss},
\[
    \sum_{n\geq 0}\pb_\alpha(n)q^n
       =\prod_{m\geq 1}\left(\frac{1+q^m}{1-q^m}\right)^\alpha
       =\Theta(-q)^{-\alpha}.
\]
Replacing $q$ by $-q$ gives the second identity in
\eqref{eq:twofamilies}.

\begin{lemma}\label{lem:exponents}
Let $\ell$ be a positive integer, and let $a$ and $b$ be integers. If
$a\equiv b\pmod{2^{\ell-1}}$, then
\[
       \Theta(q)^a\equiv\Theta(q)^b\pmod{2^\ell}.
\]
\end{lemma}

\begin{proof}
We first show by induction on $j\geq 0$ that
\begin{equation}\label{eq:period}
       \Theta(q)^{2^j}\equiv 1\pmod{2^{j+1}}.
\end{equation}
The case $j=0$ is immediate from the definition of $\Theta$. If
$\Theta(q)^{2^j}=1+2^{j+1}A(q)$ with $A(q)\in\Z[[q]]$, then
\[
    \Theta(q)^{2^{j+1}}
       =1+2^{j+2}A(q)+2^{2j+2}A(q)^2
       \equiv 1\pmod{2^{j+2}},
\]
which proves \eqref{eq:period}. Since the constant term of $\Theta(q)$
is $1$, this series is a unit in $\Z[[q]]$, and it remains a unit after
reduction modulo $2^\ell$. Hence \eqref{eq:period} with $j=\ell-1$
implies that $\Theta(q)^{a-b}\equiv 1\pmod{2^\ell}$ whenever
$2^{\ell-1}\mid a-b$, whether $a-b$ is positive or negative. The lemma
follows.
\end{proof}

Combined with \eqref{eq:twofamilies}, Lemma~\ref{lem:exponents} shows
at once that, if $d$ and $\alpha$ are positive integers with
$d\equiv-\alpha\pmod{2^{\ell-1}}$, then
\begin{equation}\label{eq:transfer}
    \pb_\alpha(n)\equiv(-1)^n r_d(n)\pmod{2^\ell}
                             \qquad\text{for all }n\geq 0.
\end{equation}
For the ordinary overpartition function, $d$ can always be taken to be
odd. This yields a direct proof of Mahlburg's conjecture which uses only
the half-integral weight assertion of Theorem~\ref{thm:main}.

\begin{proof}[Proof of Corollary~\ref{cor:mahlburg}]
For $\ell=1$ the assertion is clear, since $\pb(n)$ is even for every
$n\geq 1$. Let $\ell\geq 2$, and take $d=2^{\ell-1}-1$ and $\alpha=1$ in
\eqref{eq:transfer}. We obtain
\[
         \pb(n)\equiv(-1)^n r_{2^{\ell-1}-1}(n)\pmod{2^\ell}.
\]
By Theorem~\ref{thm:theta}, the function $\theta^d$ has the multiplier
$j(\gamma,z)^d$ on $\Gamma_0(4)$ and is holomorphic at all cusps. Since
$d$ is odd, it follows that $\theta^d$ belongs to
$M_{d/2}(\Gamma_0(4))\cap\Z[[q]]$. Theorem~\ref{thm:main}, applied with
$k=(d-1)/2$, $N=4$ and the trivial character, gives
$2^\ell\mid r_d(n)$ for almost all $n$, and the corollary follows.
\end{proof}

\subsection{Simultaneous divisibility}
For each fixed $d$, the identity $\Theta(q)^d=\sum_{n\geq 0}r_d(n)q^n$
involves a single modular form. In order to pass to all $d$ and $\alpha$
simultaneously, we must ensure that only finitely many exceptional sets
have to be combined. Lemma~\ref{lem:exponents} supplies precisely this
finiteness.

\begin{proof}[Proof of Corollary~\ref{cor:joint}]
Fix $\ell$ and $0<\varepsilon<1$, and put $M=2^{\ell-1}$. Every integer
is congruent modulo $M$ to exactly one of $1,\ldots,M$. It therefore
suffices to find arithmetic progressions on which
\begin{equation}\label{eq:finite}
       2^\ell\mid r_d(n)\qquad\text{for }1\leq d\leq M.
\end{equation}
We consider these $M$ exponents in turn.

If $d$ is odd, we apply Theorem~\ref{thm:main} to $\theta^d$, as in the
proof of Corollary~\ref{cor:mahlburg}, with $\varepsilon/M$ in place of
$\varepsilon$. If $d=2a$ is even, then
$\theta^{2a}\in\cM_{a,4,\chi_{-4}^{\,a}}$; in this case we apply
Lemma~\ref{lem:periodic} with $s=\ell$, $\eta=\varepsilon/M$ and
$S=\varnothing$. In either
case we obtain an odd squarefree positive integer $D_d$ and a set $B_d$,
periodic modulo $D_d^2$ and not containing $0$, such that
\[
      \dens B_d>1-\varepsilon/M,\qquad
      2^\ell\mid r_d(n)\quad\text{for all }n\in B_d.
\]

Let $D$ be the least common multiple of $D_1,\ldots,D_M$, and put
$B=\bigcap_{d=1}^M B_d$. The integer $D$ is again odd and squarefree.
Since each $D_d^2$ divides $D^2$, the set $B$ is periodic modulo $D^2$
and does not contain $0$. Moreover,
\[
     \dens B\geq 1-\sum_{d=1}^M(1-\dens B_d)>1-\varepsilon.
\]
Let $n\in B$. By \eqref{eq:finite} and Lemma~\ref{lem:exponents}, the
coefficient $\coeff{n}\Theta(q)^a$ is divisible by $2^\ell$ for every
$a\in\Z$. Taking positive and negative $a$ in \eqref{eq:twofamilies}, we
obtain \eqref{eq:joint} on the residue classes whose union is $B$, which
proves the second assertion of the corollary. Finally, the set of
indices at which \eqref{eq:joint} fails is independent of $\varepsilon$ and
is contained in the complement of $B$ for every choice of $\varepsilon$.
Its upper density is therefore zero, as in the proof of
Theorem~\ref{thm:main}.
\end{proof}

\begin{remark}
In order to obtain the divisibility of all powers of $\Theta(q)$
simultaneously, it suffices in fact to consider the exponents
$1\leq d\leq\ell-1$. Indeed, since $\Theta(q)-1$ has constant term $0$,
the binomial series is valid for formal power series and gives, for
every integer $a$,
\begin{equation}\label{eq:binomial}
    \Theta(q)^a=\sum_{j\geq 0}\binom{a}{j}(\Theta(q)-1)^j
       \equiv\sum_{j=0}^{\ell-1}\binom{a}{j}(\Theta(q)-1)^j
            \pmod{2^\ell}.
\end{equation}
Here the generalized binomial coefficients $\binom{a}{j}$ are integers,
also for negative $a$, and the terms with $j\geq\ell$ vanish modulo
$2^\ell$ because $\Theta(q)-1\in 2\Z[[q]]$. Expanding the powers of
$\Theta(q)-1$, we see that the right-hand side of \eqref{eq:binomial}
is a linear combination of $1,\Theta(q),\ldots,\Theta(q)^{\ell-1}$ with
integral coefficients. Consequently, if $n\geq 1$ and
\[
    r_d(n)\equiv 0\pmod{2^\ell}\qquad\text{for }1\leq d\leq\ell-1,
\]
then
\[
    \coeff{n}\Theta(q)^a\equiv 0\pmod{2^\ell}
           \qquad\text{for every }a\in\Z.
\]
Thus the number of theta powers required for the simultaneous
divisibility of all the numbers $r_d(n)$ and $\pb_\alpha(n)$ can be
reduced from $2^{\ell-1}$ to $\ell-1$. For $\ell=1$ no theta power is
required, in accordance with the congruence $\Theta(q)\equiv 1\pmod 2$.
\end{remark}

\begin{remark}
The powers of $\Theta(q)-1$ in \eqref{eq:binomial} also account for the
representation numbers occurring in Mahlburg's expansion \cite{M}. Let
$c_j(n)$ denote the number of ordered representations of $n$ as a sum
of $j$ squares of \emph{positive} integers. For $n\geq 1$,
\[
    2^j c_j(n)=\coeff{n}(\Theta(q)-1)^j
         =\sum_{d=1}^{j}(-1)^{j-d}\binom{j}{d}r_d(n).
\]
Hence, for fixed $j$ and $\ell$, Corollary~\ref{cor:joint} with $\ell+j$
in place of $\ell$ gives $2^\ell\mid c_j(n)$ for almost all $n$. In
particular, in Mahlburg's expansion
\[
     (-1)^n\pb(n)=\sum_{j=1}^{n}(-2)^j c_j(n),
\]
which is the case $a=-1$ of the first equality in \eqref{eq:binomial},
each term with $j<\ell$ is divisible by $2^\ell$ for almost all $n$,
simultaneously for these finitely many $j$. This explains why the
method of counting representations by positive squares extends to
arbitrary powers of $2$ once the divisibility of the numbers $r_d(n)$
is known.
\end{remark}

\section*{Acknowledgments}
This research was supported by the Basic Science Research Program through
the National Research Foundation of Korea (NRF) funded by the Ministry
of Science and ICT (RS-2025-16065347).

\medskip
\noindent\textbf{Use of artificial intelligence.}
The author used GPT-6.3 Astra to explore possible
approaches to the problem, develop the mathematical
arguments, and assist in drafting the manuscript.
GPT-6.3 Astra and Claude Fable 5.2 were also used for
literature searches, checking the arguments, proofreading,
and improving the exposition.
The author has independently verified all mathematical
arguments, reviewed and revised the manuscript, and takes
full responsibility for its contents.

%%%%%%%%%%%%%%%%%%%%%%%%%%%%%%%%%%%%%%%%%%%%%
%                 References                %
%%%%%%%%%%%%%%%%%%%%%%%%%%%%%%%%%%%%%%%%%%%%%

\end{document}